\documentclass[11pt,letterpaper]{amsart}
\usepackage{graphicx}
\usepackage{mathrsfs}
\usepackage{color}
\usepackage[all]{xy}
\usepackage{verbatim}
\usepackage{amssymb}
\usepackage{amsmath}
\usepackage{enumitem}
\usepackage[hidelinks]{hyperref}
\newtheorem{thm}{Theorem}[section]

\newtheorem{lem}[thm]{Lemma}
\newtheorem{prop}[thm]{Proposition}
\numberwithin{equation}{section}

\theoremstyle{definition}

\newcommand{\C}{\mathbb{C}}

\newcommand{\mP}{\mathbb{P}}

\newcommand{\m}{\mathfrak{m}}
\newcommand{\mO}{\mathcal O}

\newcommand{\mL}{\mathcal L}

\newcommand{\md}{\mathrm{d}}
\DeclareMathOperator{\Hom}{Hom}

\DeclareMathOperator{\Res}{Res}
\DeclareMathOperator{\red}{red}
\DeclareMathOperator{\Ext}{Ext}

\DeclareMathOperator{\ddiv}{div}
\DeclareMathOperator{\Spec}{Spec}

\begin{document}

\title{Non-rigidity of normal surface singularities}%
\author{Bingyi Chen}
\address{Bingyi Chen, Department of Mathematics, Sun Yat-sen University, \newline
Guangzhou, 510275, P. R. China}
\email{chenby253@mail.sysu.edu.cn}

\author{Wenchuan Hu}
\address{Wenchuan Hu, School of Mathematics, Sichuan University, \newline Chengdu, 610064, P. R. China}
\email{wenchuan@scu.edu.cn, huwenchuan@gmail.com}

\author{Peihan Wu}
\address{Peihan Wu, School of Mathematics, Sichuan University, Chengdu, 610064, P. R. China}
\email{3119567113@qq.com}

\author{Stephen S.-T.\ Yau} 
\address{Stephen S.-T.\ Yau, Department of Mathematical Sciences,
	Tsinghua University,
	Beijing, 100084, P. R. China}
\email{yau@uic.edu}

\thanks{B. Chen was supported by NSFC Grant (No. 12501060) and the start-up fund
from Sun Yat-sen University. W. Hu was supported by NSFC-RSF Grant (No. W2612040).
S. S.-T. Yau was supported by the Tsinghua University Education Foundation.}


\begin{abstract}
This paper presents a proof of a long-standing conjecture that there are no rigid normal surface singularities.

\end{abstract}
\maketitle

\section{Introduction}
By a singularity we mean a complex space germ $(X,x)$ such that $X$ is singular at $x$. A complex space germ $(X,x)$
is said to be rigid if every deformation of $(X,x)$ over an arbitrary complex space germ $(S,s)$ is trivial, that is, isomorphic to the product deformation $(X,x)\times(S,s)\to(S,s)$.

Every smooth germ is rigid. Schlessinger \cite{Sch} proved that isolated quotient singularities of dimension at least three are
rigid. In dimension two, the union of two transverse planes in $\C^4$ provides an example of a rigid, non-normal surface
singularity \cite[Example II.1.26.1(1)]{GLS}.

A long-standing conjecture (cf. \cite[Conjecture II.1.11]{GLS}) asserts that
\begin{equation}\label{conj}
\text{there are no rigid normal surface singularities.}
\end{equation}
As the two examples above illustrate, both the normality assumption and the dimension assumption are essential.

Let $(X,x)$ be a complex space germ. A first-order infinitesimal deformation of $(X,x)$ is a deformation over $\Spec(\C[\epsilon]/(\epsilon^2))$. We denote by $T^1_{(X,x)}$ the set of isomorphism classes of such deformations.
This set carries a natural $\mO_{X,x}$-module structure and hence a complex vector space structure
(cf. \cite[Proposition II.1.25]{GLS}). By \cite[Proposition II.1.26]{GLS}, $(X,x)$ is rigid if and only if $T^1_{(X,x)}=0$. Thus, conjecture \eqref{conj} is equivalent to the nonvanishing of $T^1$ for every normal surface singularity.

For a hypersurface singularity $(X,0)=(F=0)\subseteq(\C^n,0)$, the nonvanishing of $T^1$ follows immediately from the well-known formula
$$
    T^1_{(X,0)}\simeq
    \frac{\C\{z_1,\dots,z_n\}}
    {(F,\partial_1 F, \dots, \partial_n F)}.
$$
More generally, for any complete intersection singularity, the nonvanishing of $T^1$ follows immediately from its explicit
description in terms of the Jacobian matrix (cf. \cite[Exercise II.1.4.6]{GLS}).

Beyond the complete intersection case, the nonvanishing of $T^1$ was previously known for several classes of normal surface singularities. We recall some of these results below.
\begin{itemize}[leftmargin=2em]
\item Artin \cite{Art} proved that every rational surface singularity is smoothable. The same conclusion holds for normal surface singularities of embedding dimension at most four by Schaps \cite{Scha}, and for Gorenstein surface singularities of embedding dimension at most five by Waldi \cite{Wald}.

\item For quasi-homogeneous rational surface singularities, Behnke, Kahn and Riemenschneider \cite[p. 63]{BKR} obtained the lower bound $\dim_{\C} T^1\geq e-2$, where $e$ is the embedding dimension.

\item For quasi-homogeneous Gorenstein surface singularities, Yau \cite[Corollary C]{Yau} established the inequality $\dim_{\C} T^1\geq 1+p_g$, where $p_g$ denotes the geometric genus. In the non-Gorenstein case, the nonvanishing of $T^1$ for quasi-homogeneous normal surface singularities was proved by Wahl \cite[Corollary 5.5]{Wah}.

\item Karras \cite{Kar} proved that every minimally elliptic singularity deforms to a simple elliptic singularity. Moreover, for a minimally elliptic singularity of degree $d=-Z_{\mathrm{fund}}^2\geq 5$, where $Z_{\mathrm{fund}}$ denotes the fundamental cycle, Wahl \cite[Appendix, Theorem A.1(ii)]{BK} established the lower bound $\dim_{\C} T^1\geq d$. Minimally elliptic singularities of degree at most four are complete intersections by Laufer's theorem \cite[Theorem 3.13]{Lau} and hence are non-rigid.
\end{itemize}

In this paper, we prove conjecture \eqref{conj} in full generality.

\begin{thm}\label{thm:main}
Let $(X,x)$ be a normal complex surface singularity. Then
\[
    T^1_{(X,x)}\neq 0.
\]
Equivalently, there are no rigid normal surface singularities.
\end{thm}

\subsection*{Outline the proof}  Suppose that $T^1_{(X,x)}=0$ and set $U=X\setminus\{x\}$.  By a result of Behnke and Kn\"orrer \cite{BK}, every holomorphic $K_U$-valued $1$-form on $U$ can be written as
$$ \sum_{k=1}^e \md z_k\otimes\sigma_k, \quad \sigma_k\in H^0(U,K_U), $$
where $K_U$ denotes the canonical bundle of $U$ and $z_1,\dots,z_e$ are the ambient coordinates of a minimal embedding of $(X,x)$.
Using this description, we show that every holomorphic $1$-form on $U$ extends to a holomorphic $1$-form on a suitable resolution $\pi:Y\to X$. Combining Serre duality on exceptional cycles with the theorem on formal functions, we deduce that the restriction map
$$ H^1(Y,\Omega_Y^1)\longrightarrow H^1(U,\Omega_U^1) $$
is zero. In particular, the Atiyah class of $K_U$ vanishes, so $K_U$ admits a holomorphic connection.

Applying the above description of $K_U$-valued $1$-forms to the covariant derivatives of generators of the canonical
module, we show that the morphism to projective space defined by their lifts to $Y$ is constant on the exceptional
divisor. It follows that the canonical module is free. Consequently, $(X,x)$ is Gorenstein and every holomorphic
$1$-form on $U$ extends to a K\"ahler differential on $X$ (Proposition \ref{prop:Gorenstein}).

We then consider a general hyperplane section $C$ of $(X,x)$ and its normalization $\nu:H\to C$. Using local duality and Rosenlicht's residue criterion, together with Proposition \ref{prop:Gorenstein}, we show that any meromorphic function $r$ on $H$ for which $r\,\md(\nu^*h)$ is holomorphic for every $h\in\mO_{C,x}$ must itself be holomorphic and take the same value at all points of $\nu^{-1}(x)$. This forces $C$ to be smooth at $x$, contradicting the assumption that $X$ is singular at $x$.

\subsection*{AI disclosure} 
The initial proof of the main theorem was obtained with the assistance of ChatGPT.  The argument was subsequently developed, checked and  rewritten by the authors. ChatGPT was also used to assist with checking mathematical arguments and improving the exposition and language. The authors take full responsibility for the mathematical content, references, and final presentation of the paper.

\section{Preliminaries}
Let $(X,x)$ be a normal complex space germ of dimension two with $x$ singular. We work on a sufficiently small Stein representative of $(X,x)$ with $x$ as its only singular point. We shrink the representative whenever necessary. Write $A$ for $\mathcal O_{X,x}$, $\m$ for its maximal ideal, $\omega_A$ for its canonical module, $\Omega^1_A$ for the module of analytic K\"ahler differentials, $\Theta_A=\Hom_A(\Omega^1_A,A)$ for the module of vector fields, $U$ for $X\setminus \{x\}$ and $K_U=\Omega_U^2$ for the canonical bundle of $U$. 

We identify a reflexive $A$-module with the germs of sections of its restriction to $U$. 
Since $A$ is a two-dimensional normal local ring, every finitely generated reflexive $A$-module is maximal Cohen--Macaulay. In particular, $\omega_A$ and $\Theta_A$ are maximal Cohen--Macaulay. 

Let $e$ be the embedding dimension of $(X,x)$. Fix a minimal embedding $(X,x)\hookrightarrow(\C^e,0)$ and let $z_1,\dots,z_e$ be the standard coordinates on $\C^e$. Next we recall a result of Behnke and Kn\"orrer.
\begin{lem}[{\cite[Corollary 1.2 and Remark 1.3]{BK}}]\label{lem:T1=0}
If $T^1_{(X,x)}=0$, every section of $\Omega^1_U\otimes K_U$ can be written as 
\begin{equation}\label{eq}
\sum_{k=1}^e \md z_k\otimes \sigma_k, \quad \sigma_k\in H^0(U,K_U).
\end{equation}
\end{lem}

\section{Triviality of the canonical module} 
Throughout the remainder of the paper, we assume that $T^1_{(X,x)}=0$ for a contradiction. In this section, we will show that $(X,x)$ is a Gorenstein singularity.

Let $\pi:Y\to X$ be a log resolution that is an isomorphism over $U$ and principalizes both $\m$ and a fractional ideal representing $\omega_A$. Then we have
$$\m \mO_Y=\mO_Y(-Z) \quad \text{ and } \quad  \mL=\pi^*\omega_X/\text{torsion}$$ 
with $Z$ an effective divisor and $\mL$ a line bundle on $Y$. Identify $Y\setminus E$ with $U$, where $E=Z_{\red}=\cup_i E_i$ is the reduced exceptional divisor. As $(X,x)$ is a normal singularity, $E$ is connected. Choose generators $s_1,\dots,s_m$ of $\omega_A$. Their lifts generate $\mL$ after shrinking $X$, and $\mL|_U=K_U$. We denote these lifts by the same symbols. For simplicity, we use the same notation for functions on $X$ and their pullbacks to $Y$.

\begin{lem}\label{lem1}
Every section of $\Omega_U^1\otimes K_U$ extends to a section of  $\Omega_Y^1\otimes \mL$ whose image in $\Omega_{E_i}^1\otimes \mL|_{E_i}$ is zero for each $i$. 
\end{lem}
\begin{proof}
In \eqref{eq}, each $\sigma_k$ lifts to a section of $\mL$ and each $\md z_k$ pulls back to a holomorphic 1-form on $Y$. As $z_k$ is constant on $E_i$, the pullback of $\md z_k$ vanishes in the tangent direction along $E_i$.
\end{proof}

\begin{lem}\label{lem2}
Every holomorphic 1-form on $U$ extends to a holomorphic 1-form on $Y$.
\end{lem}
\begin{proof}
Let $\alpha$ be a holomorphic 1-form on $U$. For each $j$, let $V_j$ be the open subset of $Y$ where $s_j\neq 0$. Since the $s_j$ generate $\mL$, the open sets $V_j$ cover $Y$. Extending each $\alpha\otimes s_j$ to a section of $\Omega_Y^1\otimes \mL$ and dividing by $s_j$ on $V_j$, we get a holomorphic 1-form on $V_j$. These local extensions agree on overlaps by their equality on the dense open set $U$.
\end{proof}

\begin{lem}\label{lem3}
The restriction map $H^1(Y,\Omega_Y^1)\to H^1(U,\Omega_U^1)$ is zero.
\end{lem}
\begin{proof}
Set $F=\Omega^1_Y$ and $D=nZ$ for $n\geq 1$. Every section in $H^0(Y,F(D))$ restricts to a holomorphic 1-form on $U$, which extends to a holomorphic 1-form on $Y$ by Lemma \ref{lem2}. Hence $H^0(Y,F(D))=H^0(Y,F)$. The boundary map 
$$\delta_n: H^0(D, F(D)|_D)\to H^1(Y,F)$$
for $0\to F\to F(D)\to F(D)|_D\to 0$ is therefore injective.
The image of $\delta_n$ restricts to zero on $U$ because $F(D)|_D$ is supported on $E$. It suffices to show that $\delta_n$ is surjective for large enough $n$.

By Serre duality on $D$ and adjunction \cite[Theorem 2.2]{Oku},
$$H^0(D, F(D)|_D)^{\vee}\simeq H^1(D,(F^{\vee}\otimes K_Y)|_D)\simeq H^1(D,F|_D).$$
Here the last isomorphism follows from the wedge pairing on the smooth surface $Y$. 

By the theorem on formal functions \cite[\S 6, Hauptsatz IIa]{Gra} (using the $\m^n \mO_Y$-thickenings), we have 
$$H^1(Y,F)\simeq (R^1\pi_*F)_x\simeq \widehat{(R^1\pi_*F)_x} \simeq \varprojlim_n H^1(nZ, F|_{nZ}).$$
Here the first isomorphism follows from the Leray spectral sequence over the Stein base and the second follows from the fact that $(R^1\pi_*F)_x$ has finite length and is therefore $\m$-adically complete. So the kernels of the restriction maps $H^1(Y,F)\to  H^1(nZ, F|_{nZ})$ form a descending chain with zero intersection in the finite-dimensional vector space $H^1(Y,F)$. Thus the restriction is injective for large $n$. For such $n$, 
$$h^1(Y,F)\leq  h^1(D,F|_D)= h^0(D,F(D)|_D)\leq h^1(Y,F).$$
Here the last inequality follows from the injectivity of $\delta_n$. So $\delta_n$ is an isomorphism as desired.
\end{proof}

\begin{prop}\label{prop:Gorenstein}
$A$ is Gorenstein, and 
\begin{equation}\label{eqg}
H^0(U,\Omega_U^1)=\sum_{k=1}^eH^0(X,\mO_X)\, \md z_k.\\
\end{equation}
\end{prop}
\begin{proof}
The obstruction to a holomorphic connection on a line bundle is its Atiyah class \cite{Ati}. By Lemma \ref{lem3}, the Atiyah class of any line bundle on $Y$ restricts to zero on $U$. So there is a holomorphic connection $\nabla$ on $\mL|_U=K_U$.

By Lemma \ref{lem1}, each $\nabla s_j$ extends to  a section $B_j$ of $\Omega_Y^1\otimes \mL$ which vanishes in the tangent direction along $E_k$ for each $k$. On the open subset $V_j$ of $Y$ where $s_j\neq 0$, the Leibniz rule gives
$$\md(s_i/s_j)\otimes s_j=B_i-(s_i/s_j)B_j.$$
Thus the restriction of $(s_i/s_j)$ to $E_k\cap V_j$ has zero differential and hence is locally constant. As the $V_j$ form an open cover of $Y$, the map
$$E\longrightarrow \mP^{m-1}, \quad p \longmapsto [s_1(p):\dots: s_m(p)]$$
is constant on each component, and hence on the connected curve $E$. Choose a homogeneous coordinate of $\mP^{m-1}$ that does not vanish at the common image point. The corresponding section is nowhere zero near $E$, so it trivializes $K_U$ after shrinking $X$. Thus $\omega_A\simeq A$ by reflexive extension. Dividing \eqref{eq} by a generator of $\omega_A$ proves \eqref{eqg}.
\end{proof}

\section{Proof of the main theorem}
Take a general linear combination $f$ of the $z_k$. Set $C=(f=0)$, $C^{\circ}=C\setminus \{x\}$ and $R=A/(f)$. On the resolution $Y$, we write $$\ddiv(f)=Z+H,$$
where $H$ is the  strict transform of $C$. The map $\nu:H\to C$ is an isomorphism over $C^{\circ}$. As the divisors $\ddiv(z_k)-Z$, $k=1,\dots,e$, span a  base-point-free linear system on $Y$ and as $H$ is a general member of this system, by Bertini's theorem, we may assume that $H$ is smooth, avoids the nodes of $E$, and meets each $E_i$ transversely. 
So the map $\nu:H\to C$ is the normalization. Let $p_1,\dots,p_s$ be the points of $H$ over $x$, with local parameters $t_1,\dots,t_s$. Denote by  $\overline{R}$ the integral closure of $R$ in its total ring of fractions. Then $\overline{R}=\prod_{j=1}^{s} \C\{t_j\}$. We identify $R$ with its image in $\overline{R}$.

\begin{lem}\label{lem4}
Let $r$ be a meromorphic function on $H$ that is holomorphic away from the $p_j$. If $r\, \md(\nu^*h)$ is holomorphic on $H$ for every $h\in R$, then there is a holomorphic 1-form $\beta$ on $U$ such that 
\begin{equation}\label{eqA}
\beta|_{C^{\circ}}=r \, \md f \quad \text{in } \Omega^1_U|_{C^{\circ}}.
\end{equation}
\end{lem}
\begin{proof}
Pick a generator $\eta$ of $\omega_A$. By adjunction, the residue $\eta_C=\Res_C(\eta/f)$ generates the dualizing module $\omega_R$. 
By Rosenlicht's description of the dualizing sheaf of a reduced curve \cite{Ros} (see also \cite[IV.9]{Ser}), we have a natural inclusion
\begin{equation}\label{eq1}
\bigoplus_{j=1}^s \C\{t_j\}\, \md t_j \subseteq \omega_R = R\, \eta_C.
\end{equation}

Denote by $i$ the inclusion $C^{\circ}\hookrightarrow U$. For any $\theta\in \Theta_A$, we claim that
\begin{equation}\label{eq2}
\theta(f)|_{C^{\circ}}\cdot \eta_C=i^*(\iota_{\theta} \eta).
\end{equation}
Indeed, in a coordinate chart $(f,z)$ with $\eta=u \, \md f\wedge \md z$, both sides are equal to the restriction of $u \, \theta(f) \, \md z$ to $C^{\circ}$. By \eqref{eqg}, $\iota_{\theta} \eta$ is an $A$-linear combination of $\md z_k$, $k=1,\dots,e$. So the right side of \eqref{eq2} is an $R$-linear combination of differentials of the form $\md h$ with $h\in R$. By the hypothesis of the lemma, multiplying this $R$-linear combination by $r$ yields a differential whose pullback to the normalization is holomorphic. By \eqref{eq1} and \eqref{eq2},
$$r\,  \theta(f)|_{C^{\circ}}\cdot \eta_C\in R\, \eta_C.$$
Dividing by $\eta_C$ gives an $A$-linear map
\begin{align*}
\varphi:\quad  \Theta_A &\longrightarrow R\\
\theta &\longmapsto r\,  \theta(f)|_{C^{\circ}}.
\end{align*}

Since $\Theta_A$ is  maximal Cohen--Macaulay and $A$ is Gorenstein, local duality \cite[Ch. V, Corollary 6.3]{Har} yields 
$$\Ext^1_A(\Theta_A,A)\simeq \Ext^1_A(\Theta_A,\omega_A)=0.$$ 
Applying $\Hom_A(\Theta_A,-)$ to $0\to A\xrightarrow{f} A\to R\to 0$, we get the surjection
$$\Hom_A(\Theta_A, A) \twoheadrightarrow  \Hom_A(\Theta_A, R).$$
Lift $\varphi\in\Hom_A(\Theta_A, R)$ to $\Hom_A(\Theta_A, A)$. Over $U$ this lift is a holomorphic 1-form $\beta$. Then on $C^{\circ}$,  we have $\beta(\theta)=r\, \theta(f)$ for any $\theta\in \Theta_A$. As a finite set of generators of $\Theta_A$ generates $\Theta_U$ at every point of $U$ after shrinking $X$, this implies \eqref{eqA}.
\end{proof}
\begin{lem}\label{lem5}
Let $r$ be a meromorphic function on $H$ that is holomorphic away from the $p_j$. If $r\, \md(\nu^*h)$ is holomorphic on $H$ for every $h\in R$, then $r$ is holomorphic at the $p_j$ and $r(p_1)=\dots=r(p_s)$.
\end{lem}
\begin{proof}
By Lemma \ref{lem4}, there is a holomorphic 1-form $\beta$ on $U$ satisfying \eqref{eqA}. By \eqref{eqg}, we can write $\beta=\sum_k a_k\, \md z_k$ with $a_k\in A$. Set $g=\sum_k a_k(x)z_k\in \m$. Since $g\in\m$ and $\m\mO_Y=\mO_Y(-Z)$, while $f$
generates $\mO_Y(-Z)$ on $Y\setminus H$, the quotient $g/f$ is holomorphic on $Y\setminus H$. We will show that $(g/f)|_E$ and $r$ extend holomorphically across each $p_j$ on $E$ and $H$ respectively, and that their extensions agree at $p_j$.

Fix such a point $p$. Choose local coordinates $(t,y)$ centered at $p$ with $E=(t=0)$ and $H=(y=0)$. Absorbing a unit into $y$, we can write
$$f=t^by,\quad z_k=t^bu_k, \quad g=t^bu, \quad u=\sum_k a_k(x)u_k,$$
where $b>0$ is the coefficient in $Z$ of the unique irreducible component of $E$ passing through $p$ and each $u_k$ is a holomorphic function on this chart. Then we have 
\begin{align*}
&\beta=t^{b-1}\sum_{k} a_k \Big(b u_k+t \frac{\partial u_k}{\partial t}\Big)\, \md t+t^b  \sum_k a_k \frac{\partial u_k}{\partial y}\, \md y,\quad \text{and}\\
&\md f=bt^{b-1}y \, \md t+t^b\, \md y.
\end{align*}
On $y=0$ with $t\neq 0$, comparing the coefficients of $t^{b-1}\, \md t$ and $t^b\, \md y$
on both sides of \eqref{eqA}, we obtain
\begin{align*}
&\sum_k a_k(t,0)\Big(bu_k(t,0)+t\frac{\partial u_k}{\partial t}(t,0)\Big)=0,\quad \text{and}\\
&\sum_k a_k(t,0)\frac{\partial u_k}{\partial y}(t,0)=r(t).
\end{align*}
The second equality extends $r$ holomorphically across $p$. Note that $a_k(0,0)=a_k(x)$. Setting $t=0$ in both equalities gives
$$b\, u(0,0)=0\quad \text{ and }\quad r(p)= \frac{\partial u}{\partial y}(0,0).$$
It follows that
$$\lim_{y\to 0} \frac{u(0,y)}{y}= \frac{\partial u}{\partial y}(0,0)=r(p).$$
So $(g/f)|_E$ has a  removable singularity at $p$ with value $r(p)$. This extends $(g/f)|_E$ to a holomorphic function on $E$, which is constant since $E$ is compact and connected. Thus $r(p_1)=\dots=r(p_s)$.
\end{proof}

\begin{proof}[Proof of Theorem \ref{thm:main}]
Suppose that $T^1_{(X,x)}=0$. 

If $s\geq 2$, take $r=(1,0,\dots,0)\in \overline{R}$. Multiplying by $r$ preserves holomorphic differentials on the normalization, but $r(p_1)\neq r(p_2)$. This contradicts Lemma \ref{lem5}.

Suppose $s=1$ and write $t=t_1,\,  p=p_1$. Since $x$ is singular and $f\in \m$, the curve $C$ is singular at $x$ as well. No element $h\in R$ has a nonzero linear term in $t$. Otherwise $\overline{R}=\C\{t\}=\C\{h-h(x)\}\subseteq R$ and hence $R$ is regular, a contradiction. Thus $\md(\nu^* h)$ vanishes to order at least 1 at $p$ for every $h\in R$. Take $r=1/t$. Then $r \, \md(\nu^*h)$ is holomorphic on $H$ for every $h\in R$. Lemma \ref{lem5} forces $r=1/t$ to be holomorphic, again a contradiction. This proves $T^1_{(X,x)}\neq 0$.
\end{proof}


\begin{thebibliography}{99}

\bibitem{Art}
M. Artin, \emph{Algebraic construction of Brieskorn's resolutions},
J. Algebra \textbf{29} (1974), 330--348.

\bibitem{Ati}
M. F. Atiyah, \emph{Complex analytic connections in fibre bundles},
Trans. Amer. Math. Soc. \textbf{85} (1957), 181--207.

\bibitem{BK}
K. Behnke and H. Kn\"orrer, \emph{On infinitesimal deformations of rational surface singularities},
Compositio Math. \textbf{61} (1987), 103--127.


\bibitem{BKR}
K. Behnke, C. Kahn and O. Riemenschneider, \emph{Infinitesimal deformations of quotient surface singularities}, Banach Center Publ. \textbf{20} (1988), 31--66.

\bibitem{Gra}
H. Grauert, \emph{Ein Theorem der analytischen Garbentheorie und die Modulr\"aume komplexer Strukturen},
Publ. Math. Inst. Hautes \'Etudes Sci. \textbf{5} (1960), 5--64.
Correction, ibid. \textbf{16} (1963), 35--36.


\bibitem{GLS}
G.-M. Greuel, C. Lossen and E. Shustin, \emph{Introduction to Singularities and Deformations},
Springer Monographs in Mathematics, Springer, Berlin, 2007.

\bibitem{Har}
R. Hartshorne,
\emph{Residues and Duality}, Lecture Notes in Mathematics, vol. 20,
Springer-Verlag, Berlin, 1966.


\bibitem{Kar}
U. Karras, \emph{Normally flat deformations of rational and minimally elliptic singularities}, Proc. Sympos. Pure Math. \textbf{40}, Part 1 (1983), 619--639.

\bibitem{Lau} H. B. Laufer,
\emph{On minimally elliptic singularities}, Amer. J. Math. \textbf{99} (1977), no. 6, 1257--1295.



\bibitem{Oku}
T. Okuma, \emph{Plurigenera of Surface Singularities}, Nova Science Publishers, Inc., Huntington, NY, 2000.


\bibitem{Ros} M. Rosenlicht,
\emph{Equivalence relations on algebraic curves},
Ann. of Math. (2) \textbf{56} (1952), 169--191.


\bibitem{Scha}
M. Schaps, \emph{Deformations of Cohen--Macaulay schemes of codimension 2 and non-singular deformations of space curves}, Amer. J. Math. \textbf{99} (1977), 669--685.

\bibitem{Sch}
M. Schlessinger, \emph{Rigidity of quotient singularities},
Invent. Math. \textbf{14} (1971), 17--26.

\bibitem{Ser} J.-P. Serre, \emph{Algebraic Groups and Class Fields}, Graduate Texts in Mathematics, vol. 117, Springer-Verlag, New York, 1988.



\bibitem{Wah}
J. Wahl, \emph{Deformations of quasi-homogeneous surface singularities}, Math. Ann. \textbf{280} (1988), 105--128.

\bibitem{Wald}
R. Waldi, \emph{Deformation von Gorenstein-Singularitäten der Kodimension 3}, Math. Ann. \textbf{242} (1979), 201--208.

\bibitem{Yau}
S. S.-T. Yau, \emph{Existence of $L^2$-integrable holomorphic forms and lower estimates of $T_V^1$},
Duke Math. J. \textbf{48} (1981), 537--547.

\end{thebibliography}
\end{document}